\documentclass[reqno, 11pt]{article}

\usepackage{enumerate}
\usepackage{needspace}
\usepackage{latexsym}
\usepackage{amsmath}
\usepackage{amsfonts}
\usepackage{amsthm}
\usepackage{amssymb,mathtools}
\usepackage{newlfont}
\usepackage{graphics}
\usepackage{color}
\usepackage{float}
\usepackage{diagbox}
\usepackage{tocloft}
\usepackage{titlesec}
\usepackage{booktabs,array,longtable,enumitem,microtype}
\usepackage{extpfeil}
\usepackage{centernot}

\usepackage[linesnumbered,ruled,vlined]{algorithm2e}
\usepackage{url}

\usepackage[margin=1in]{geometry}

\usepackage{tabularx}
\usepackage[T1]{fontenc}
\usepackage{lmodern}
\usepackage{rotating}
\usepackage{multirow}
\usepackage{extarrows}
\usepackage[sort,compress,numbers]{natbib}
\usepackage[utf8]{inputenc}
\usepackage{xcolor}
\usepackage{listings}
\usepackage{aliascnt}
\usepackage[pagebackref,colorlinks=true,linkcolor=blue,citecolor=red,urlcolor=blue]{hyperref}
\usepackage[nameinlink,noabbrev,capitalize]{cleveref}
\numberwithin{equation}{section}

\setlist[enumerate]{label=\textup{(\roman*)},leftmargin=*}
\newtheorem{theorem}{Theorem}[section]
\newaliascnt{proposition}{theorem}
\newtheorem{proposition}[proposition]{Proposition}
\aliascntresetthe{proposition}
\newaliascnt{lemma}{theorem}
\newtheorem{lemma}[lemma]{Lemma}
\aliascntresetthe{lemma}
\newaliascnt{corollary}{theorem}

\aliascntresetthe{corollary}

\theoremstyle{definition}
\newaliascnt{definition}{theorem}

\aliascntresetthe{definition}
\newaliascnt{remark}{theorem}

\aliascntresetthe{remark}
\newaliascnt{example}{theorem}

\aliascntresetthe{example}
\newaliascnt{conjecture}{theorem}

\aliascntresetthe{conjecture}
\newaliascnt{question}{theorem}

\aliascntresetthe{question}
\newaliascnt{problem}{theorem}
\newtheorem{problem}[problem]{Open Problem}
\aliascntresetthe{problem}
\newaliascnt{alg}{theorem}

\aliascntresetthe{alg}

\allowdisplaybreaks[4]

\SetKwInput{KwInput}{Input}                
\SetKwInput{KwOutput}{Output}              

\newcommand{\R}{\mathbb R}
\newcommand{\Z}{\mathbb Z}
\DeclareMathOperator{\vol}{vol}
\DeclareMathOperator{\conv}{conv}

\newcommand{\Q}{\mathbb Q}
\DeclareMathOperator{\GL}{GL}
\DeclareMathOperator{\Aff}{Aff}
\DeclareMathOperator{\relint}{relint}

\title{Ehrhart-equivalent lattice polytopes are $\mathrm{GL}_d(\mathbb{Z})$-equidecomposable}

\author{Feihu Liu$^{\color{blue} \dag}$, Jinlong Tang$^{\color{blue} \ddag}$, and Sihao Tao$^{\color{blue} \S}$
\\[2mm]
{\small $^{\color{blue} \dag}$ Center for Combinatorics, LPMC,}\\[-0.8ex]
{\small Nankai University, Tianjin 300071, P.R.~China}\\
{\small $^{\color{blue} \ddag, \S}$ School of Mathematical Sciences,}\\[-0.8ex]
{\small Capital Normal University, Beijing, 100048, P.R.~China}\\
{\small {\color{blue} $^\dag$} Email address: \url{liufeihu7476@163.com}}\\
{\small {\color{blue} $^\ddag$} Email address: \url{jinlong\_tang@cnu.edu.cn}}\\
{\small {\color{blue} $^\S$} Email address: \url{sihao\_tao@cnu.edu.cn}}\\
}

\date{\today}

\begin{document}

\maketitle

\begin{abstract}
Let $P,Q\subset \mathbb{R}^d$ be lattice polytopes with $d\geq1$. We prove that $P$ and $Q$ are Ehrhart equivalent if and only if they are $\mathrm{GL}_d(\mathbb{Z})$-equidecomposable. That is, $P$ and $Q$ have the same Ehrhart polynomial if and only if they admit finite partitions into relatively open rational simplices such that corresponding pieces are affinely unimodularly equivalent. This resolves a well-known open problem raised by Haase and McAllister and subsequently reformulated by Erbe, Haase, and Santos.
\end{abstract}

\noindent
\begin{small}
\emph{2020 Mathematics Subject Classification}: Primary 52B20; Secondary 52B11, 52B45.
\end{small}

\noindent
\begin{small}
\emph{Keywords}: Lattice polytope; Ehrhart polynomial; Ehrhart equivalent; Equidecomposability; Affine unimodular transformation.
\end{small}


\section{Introduction}

Let $P\subset\R^d$ be a \emph{rational polytope}, i.e., the convex hull of finitely many points in $\Q^d$. 
If all its vertices belong to $\Z^d$, then $P$ is a \emph{lattice polytope}. 
For each nonnegative integer $n$, we set $nP=\{nx:x\in P\}$. 
The \emph{Ehrhart function} of $P$ counts the lattice points in these dilates,
$$L_P(n)=\#(nP\cap\Z^d),\qquad n=0,1,2,\ldots .$$
For a nonempty lattice polytope, Ehrhart \cite{Ehrhart1962} proved that $L_P(n)$ is a polynomial in $n$ of degree $\dim P$ with constant term $1$.
Its leading coefficient is the volume of $P$.
This polynomial is also called the \emph{Ehrhart polynomial} of $P$.
This degree is the dimension of the affine span even when $P$ has dimension less than $d$~\cite[Theorem~1.1]{HM2008}.

We recall some key definitions; see also~\cite{TW2021,HM2008,Greenberg}.
Two rational polytopes $P, Q\subseteq \mathbb{R}^d$ are \emph{Ehrhart equivalent} if $L_P(n)=L_Q(n)$ for all $n\geq0$.
An \emph{affine unimodular transformation} $\tau: \mathbb{R}^d\rightarrow \mathbb{R}^d$ is a map of the form
\[\tau(x)=Ux+b,\ \ x\in \mathbb{R}^d,\]
where $U \in \mathrm{GL}_d(\mathbb{Z})=\{U\in\Z^{d\times d}:\det U=\pm1\}$ and $b\in \mathbb{Z}^d$. 
The set of such transformations is denoted $\Aff_d(\Z)$ (or $\mathrm{GL}_d(\mathbb{Z})\ltimes \mathbb{Z}^d$).
Two sets $S,T$ are \emph{affinely unimodularly equivalent} if $T=\tau(S)$ for some $\tau\in\Aff_d(\Z)$.

For a simplex $\sigma=\conv(v_0,\ldots,v_j)$ with affinely independent vertices, let $\relint(\sigma)$ denote its interior in its affine span. In particular, $\relint(\{v\})=\{v\}$.
Two rational polytopes $P, Q \subseteq \mathbb{R}^d$ are \emph{$\mathrm{GL}_d(\mathbb{Z})$-equidecomposable} if there exist rational
simplices $\sigma_1,\ldots,\sigma_m$ and affinely unimodular transformations $g_1,\ldots,g_m\in\Aff_d(\Z)$ such that
\begin{equation}\label{intro:eq:partition}
 P=\bigsqcup_{i=1}^m\relint(\sigma_i),\qquad
 Q=\bigsqcup_{i=1}^m g_i\bigl(\relint(\sigma_i)\bigr).
\end{equation}
Here $\bigsqcup$ denotes disjoint union.
For convenience, we write $P\sim Q$ if $P$ and $Q$ are $\GL_d(\Z)$-equidecomposable.

Unimodular equivalence implies both Ehrhart equivalence and $\mathrm{GL}_d(\mathbb{Z})$-equidecomposability.
For progress on algorithms for unimodular equivalence, we refer to \cite{ACF,LTX2026}.
From \eqref{intro:eq:partition}, we know that \(\mathrm{GL}_d(\mathbb{Z})\)-equidecomposability implies Ehrhart equivalence.
For $n\geq1$ and $g_i(x)=U_ix+b_i$, the map $z\mapsto U_i z+nb_i$ is a bijection of $\Z^d$ and takes $n\relint(\sigma_i)$ onto $n g_i(\relint(\sigma_i))$. Therefore, we have 
$$L_P(n)=\sum_{i=1}^{m}\#\bigl(n\relint(\sigma_i)\cap\Z^d\bigr)
 =\sum_{i=1}^{m}\#\bigl(n g_i(\relint(\sigma_i))\cap\Z^d\bigr)
 =L_Q(n).$$
For nonempty $P,Q$ we also have $0P=0Q=\{0\}$.

The following open problem can be traced back to Haase and McAllister; \cite[Question~4.1]{HM2008}, and was later reformulated by Erbe, Haase, and Santos~\cite[p.~5374]{EHS2019} as follows.

\begin{problem}{(Haase and McAllister; \cite[Question~4.1]{HM2008})}\label{MainQuestion}
Is it true that every pair of Ehrhart equivalent lattice polytopes are $\GL_d(\Z)$-equidecomposable ?
\end{problem}

\cref{MainQuestion} exhibits a direct analogy to Hilbert's third question \cite{Dehn1901,Hilbert1990}, which investigates whether equal-volume polytopes can be dissected into finitely many congruent pieces. In our setting, the Ehrhart polynomial serves as the invariant replacing volume, and unimodular transformations supplant the use of rigid motions.

\cref{MainQuestion} concerns lattice polytopes rather than rational polytopes, for the following reason.
Haase and McAllister~\cite[Question~4.1]{HM2008} asked whether Ehrhart equivalence implies $\GL_d(\Z)$-equidecomposability for rational polytopes. They proved that $L_P(n)=L_Q(n)$ implies $kP\sim kQ$ for some integer $k\geq1$ \cite[Definition~4.2 and Proposition~4.3]{HM2008}.
Turner and Wu~\cite[Theorem~1.3]{TW2021} constructed infinitely many pairs of rational triangles with $L_P(n)=L_Q(n)$ and $P\not\sim Q$.
Erbe, Haase, and Santos~\cite{EHS2019} proved \cref{MainQuestion} in the three-dimensional case.

In this paper, we obtain the following answer to \cref{MainQuestion}.

\begin{theorem}\label{main:theorem}
Let $P,Q\subset\R^d$ be lattice polytopes with $d\geq1$. Then $P$ and $Q$ are Ehrhart equivalent if and only if they are $\GL_d(\Z)$-equidecomposable.
\end{theorem}

In particular, \cref{main:theorem} and the maps $z\mapsto U_i z+kb_i$ imply that, for lattice polytopes,
$$L_P=L_Q \quad\Longrightarrow\quad kP\sim kQ \qquad\text{for every integer }k\geq1.$$
In \cref{main:theorem}, the denominators of the vertices of the $\sigma_i$ may depend on $P$ and $Q$. For $p\in\Q^d$ we use the convention $\operatorname{den}(p)=\min\{q\in\Z_{\geq1}: qp\in\Z^d\}$.

To prove \cref{main:theorem}, we first deduce from the Betke--Kneser theorem that
$$L_P=L_Q\quad\Longrightarrow\quad P\sqcup R\sim Q\sqcup R\quad\text{for some finite disjoint union }R.$$
We then cancel $R$. 
Zylev~\cite{Zylev1965} used exchanges of small pieces in the classical cancellation problem. 
Kantor~\cite[Proposition~7]{Kantor1998} stated a cancellation theorem for closed rational pieces with disjoint interiors under affine unimodular transformations.
This motivates us to prove \cref{main:theorem} by cancelling~$R$.

The paper is organized as follows.
In \cref{sec:stable}, we first introduce the piecewise unimodular map and establish the relation $P\sqcup R\sim Q\sqcup R$.
We then prove \cref{main:theorem} under the assumption that \cref{cancel:thm} holds.
In \cref{Section-Three-Small}, we use the piecewise unimodular bijection $X\sqcup R\longrightarrow Y\sqcup R$ to make the volume of $R$ arbitrarily small. 
In \cref{sec:shears}, after affine unimodular changes of coordinates, two full dimensional lattice polytopes contain a common full dimensional rational polytope $H$ with $[0,e_1]\subset H$.
We embed a set of sufficiently small volume into $H$ apart from finitely many rational points. 
Finally, we prove \cref{cancel:thm} required in \cref{sec:stable}.

\section{Reduction to cancellation}\label{sec:stable}

\subsection{Rational polyhedral sets}

A bounded set $X\subset\R^d$ is called a \emph{rational polyhedral
set} if it satisfies either of the following equivalent conditions.
\begin{enumerate}
\item There exist rational simplices $\sigma_1,\ldots,\sigma_m$ such
that $X=\bigsqcup_{i=1}^{m}\relint(\sigma_i)$.
\item The set $X$ can be obtained from rational affine half-spaces
by finitely many unions, intersections, and differences.
\end{enumerate}

To see that \textup{(i)} implies \textup{(ii)}, it suffices to prove the assertion for each individual $X=\operatorname{relint}(\sigma)$.
Let $\sigma = \operatorname{conv}(v_0, \dots, v_j)$ be a rational $j$-simplex with affine span $H$:
$$H = v_0 + W, \qquad W = \operatorname{span}_{\mathbb{R}}\{v_1 - v_0, \dots, v_j - v_0\}.$$
Thus, $W^\perp = \{a \in \mathbb{R}^d : a \cdot (v_i - v_0) = 0 \text{ for all }  1 \le i \le j\}$.
Its fundamental system of solutions consists entirely of rational vectors, denoted by $a_1,\dots,a_{d-j}\in\mathbb{Q}^d$.
Therefore, we have
$$x \in H \iff x - v_0 \in W = (W^\perp)^\perp \iff a_k \cdot (x - v_0) = 0\quad (1 \le k \le d-j).$$
The space $H$ is defined by rational affine equations.
For any $x\in H$, since $v_0,\dots,v_j$ are affinely independent, $x$ can be written uniquely as an affine combination:
$$x=\sum_{i=0}^j \lambda_i(x)v_i,\qquad \sum_{i=0}^j \lambda_i(x)=1.$$
Here the coefficients $\lambda_0(x),\dots,\lambda_j(x)\in\mathbb{R}$ are precisely the \emph{barycentric coordinates} of $x$ on $H$.

Note that each $\lambda_i(x)$ is originally defined only on $H$, whereas condition (ii) requires cutting by half-spaces in all of $\mathbb R^d$. Hence each $\lambda_i(x)$ must be extended to a rational affine form on $\mathbb R^d$, i.e., a function of the form
\[
\tilde{\lambda}_i(x)=u_i\cdot x+\beta_i,\qquad u_i\in\mathbb Q^d,\ \beta_i\in\mathbb Q.
\]
The construction of this extension is straightforward. Since $w_1=v_1-v_0,\dots,w_j=v_j-v_0\in\mathbb Q^d$ are linearly independent, extend them to a basis $w_1,\dots,w_j,w_{j+1},\dots,w_d$ of $\mathbb Q^d$. 
Let $M=(w_1\;\cdots\;w_d)\in\operatorname{GL}_d(\mathbb Q)$. 
Then all entries of $M^{-1}$ are rational. 
For any $x\in\mathbb R^d$, set $(y_1(x),\dots,y_d(x))^T=M^{-1}(x-v_0)$.
Each $y_i(x)$ is a rational affine form in $x$. 
For $x\in H$, we have $x-v_0=\sum_{i=1}^j\lambda_i(x)w_i$.
By comparing coefficients with $x-v_0=\sum_{i=1}^d y_i(x)w_i$, we obtain, for all $x\in H$,
$$\lambda_i(x)=y_i(x)\quad(1\le i\le j),\qquad\lambda_0(x)=1-\sum_{i=1}^j y_i(x).$$
Thus, by setting
$$\tilde{\lambda}_i(x)=y_i(x)\quad(1\le i\le j),\qquad\tilde{\lambda}_0(x)=1-\sum_{i=1}^j y_i(x),$$
we extend the barycentric coordinates to rational affine forms on all of $\mathbb R^d$.

Since $\sigma = \{x \in H : \lambda_i(x) \ge 0 \text{ for } 0 \le i \le j\}$, we have
$$\relint(\sigma)=\{x\in H:\lambda_i(x)>0\text{ for }0\leq i\leq j\}.$$
It follows that 
$$\operatorname{relint}(\sigma) = \left(\bigcap_{k=1}^{d-j} \{x \in \mathbb{R}^d : a_k \cdot x = a_kv_0\}\right) \cap \left(\bigcap_{i=0}^j \{x \in \mathbb{R}^d : \tilde{\lambda}_i(x) > 0\}\right).$$
For the equality case, it is the intersection of two closed half-spaces:
$$\{x : a_k \cdot x = a_kv_0\} = \{x : a_k \cdot x \le a_kv_0\} \cap \{x : a_k \cdot x \ge a_kv_0\}.$$
For strict inequalities, it is the difference of two closed half-spaces:
$$\{x : \tilde{\lambda}_i(x) > 0\} = \{x : \tilde{\lambda}_i(x) \ge 0\} \setminus \{x : \tilde{\lambda}_i(x) \le 0\}.$$
Therefore, each relatively open rational simplex satisfies \textup{(ii)}.

Conversely, let $H_1,\ldots,H_s$ be the boundary hyperplanes of the
half-spaces in a description of $X$ as in \textup{(ii)}. 
Let
$$H_h = \left\{x \in \mathbb{R}^d : \ell_h(x) = a_h \cdot x - c_h = 0,\quad a_h \in \mathbb{Q}^d \setminus \{0\},\ c_h \in \mathbb{Q} \right\}, \quad (h = 1, \dots, s).$$
Since $X$ is bounded, one can always choose a sufficiently large rational box $B=[-M,M]^d$, $M\in\mathbb Q_{>0}$, such that $X\subset B$.
These hyperplanes induce a polytopal subdivision of a rational box containing $X$:
$$B = \bigsqcup_{F \in \mathcal{P}} \operatorname{relint}(F),$$
where $F$ is a nonempty face of $\mathcal{P}$.
Every face has rational vertices.
Fix a nonempty face $F\in\mathcal P$ and a defining form $\ell_h$. 
Since $F$ is a face of the closed polytope cut out by $H_h$, it lies entirely in one of the closed half-spaces bounded by $H_h$.
Thus, the sign of each defining affine form is constant on its relative interior. 
Then, for each face $F\in\mathcal P$, there are only two possibilities: either $\operatorname{relint}(F) \subset X$ or $\operatorname{relint}(F)\cap X=\varnothing$.
Therefore, $X$ is a union of relative interiors of faces of the subdivision:
$$X = \bigsqcup_{\substack{F \in \mathcal{P} \\ \operatorname{relint}(F) \subset X}} \operatorname{relint}(F).$$

For each nonempty face $F$ with vertices $v_1,\ldots,v_t$, set $b_F=\frac{1}{t}\sum_{i=1}^{t}v_i \in \mathbb{Q}^d$. 
For an arbitrary strictly increasing chain of nonempty faces $F_0 \subsetneq F_1 \subsetneq \cdots \subsetneq F_r$, in $\mathcal P$, let
\[
\sigma=\operatorname{conv}(b_{F_0},\dots,b_{F_r}).
\]
It is clear that $\sigma$ is a simplex.
These simplices indexed by chains of nonempty faces, form the barycentric subdivision~\cite[Section~14.5.4, p.~285]{Lee1997}. 
This triangulation agrees on common faces. Thus, we have
$$B = \bigsqcup_{\text{All chains } F_0 \subsetneq \cdots \subsetneq F_r} \operatorname{relint}\big(\operatorname{conv}(b_{F_0}, \dots, b_{F_r})\big).$$
Each simplex has rational vertices, and its relative interior lies in $\relint(F_r)$ since the coefficient of $b_{F_r}$ is positive there.  The chains with $\relint(F_r)\subset X$ therefore give 
$$X = \bigsqcup_{\substack{F_0 \subsetneq \cdots \subsetneq F_r \\ \operatorname{relint}(F_r) \subset X}} \operatorname{relint}\big(\operatorname{conv}(b_{F_0}, \dots, b_{F_r})\big).$$
This satisfies \textup{(i)}.

Condition \textup{(ii)} gives closure under finite unions,
intersections, and differences. In the notation above, we also have
\[
 \overline X=\bigcup_{i=1}^{m}\sigma_i,\qquad
 \partial X\subseteq\bigcup_{h=1}^{s}H_h.
\]
The first identity follows from the finiteness of the partition in
\textup{(i)}. Thus, $\overline X$ is rational polyhedral. The inclusion
follows because each defining affine form has locally constant sign off the union of the hyperplanes. In particular, $\partial X$ has $d$-dimensional volume zero.

\subsection{Piecewise unimodular maps}

We take disjoint unions in finitely many labeled copies of $\R^d$.
For $X=\bigsqcup_{\nu=1}^{s}X_\nu$, with $X_\nu$ in the $\nu$-th copy, closure and interior are taken in each copy separately, and
$$\vol(X)=\sum_{\nu=1}^{s}\vol(X_\nu),$$
where $\vol(X_\nu)$ denotes $d$-dimensional Euclidean volume.
A map $F\colon X\to Y$ is \emph{piecewise unimodular} if it has a description
\[
 X=\bigsqcup_{i=1}^{m}D_i,\qquad F(x)=g_i(x)\quad(x\in D_i),\qquad g_i\in\Aff_d(\Z)\quad(1\leq i\leq m),
\]
where each $D_i$ is a rational polyhedral set in one source copy and $g_i$ takes $D_i$ into a specified target copy. 
We write $X\sim Y$ if there is a piecewise unimodular bijection $X\to Y$.

Every restriction of $F$ to a rational polyhedral subset $A$ is piecewise unimodular, with pieces $A\cap D_i$. 
If a second map $G\colon Y\to Z$ agrees with $h_j\in\Aff_d(\Z)$ on a part $E_j$ of its partition, then
\[
 (G\circ F)(x)=(h_j\circ g_i)(x) \qquad\bigl(x\in D_i\cap g_i^{-1}(E_j)\bigr).
\]
The nonempty intersections for which $g_i(D_i)$ and $E_j$ lie in the same copy form a finite rational polyhedral partition of $X$. If $F$ is injective, then the images $g_i(D_i)$ are pairwise disjoint rational polyhedral sets, and $F^{-1}$ agrees with $g_i^{-1}$ on $g_i(D_i)$. 
Together with the identity map, these properties show that $\sim$ is an equivalence relation.

For polytopes, this notation agrees with \eqref{intro:eq:partition}.
Indeed, the maps in an equidecomposition give a piecewise unimodular bijection. Conversely, for a piecewise unimodular bijection $F$, we may partition each $D_i$ into relatively open rational simplices by
\textup{(i)}. Their images under $g_i$ are again relatively open rational simplices. Since $F$ is bijective, all of these images
together partition the target.

\subsection{A common summand}

We consider finite disjoint unions $X=\bigsqcup_{\nu=1}^{s}X_{\nu}$ of rational polyhedral sets lying in finitely many labeled copies of $\mathbb R^{d}$, and we have shown that the piecewise unimodular bijection relation $\sim$ is an equivalence relation. 
Let $M$ be the set of equivalence classes of all such finite disjoint unions under $\sim$.
We define an addition on $M$ by
$\langle X\rangle+\langle Y\rangle:=\langle X\sqcup Y\rangle.$
Then we prove that $(M,+,0)$ is a commutative monoid.
If $X \sim X'$ and $Y \sim Y'$, then $X \sqcup Y \sim X' \sqcup Y'$.
Consequently, the addition is well-defined.
It is clear that $X \sqcup Y \sim Y \sqcup X$ and $(X \sqcup Y) \sqcup Z \sim X \sqcup (Y \sqcup Z)$.
Since $X \sqcup \varnothing \sim X$, its zero element is $\langle \varnothing \rangle$.

\begin{lemma}\label{stable:lem:sum}
Let $P,Q\subset\R^d$ be Ehrhart-equivalent lattice polytopes. There exists a finite disjoint union $R$ of rational polyhedral sets such that $P\sqcup R\sim Q\sqcup R$.
\end{lemma}

\begin{proof}
Let $G$ be the Grothendieck group (i.e., group completion) of this monoid $M$. 
It is generated by the classes $[X]$ with the relations $[X\sqcup Y]=[X]+[Y]$. 
Equivalently, $G$ is the quotient of the free abelian group generated by the $\sim$-equivalence classes by the relations
$[X\sqcup Y]=[X]+[Y]$.
The group completion criterion~\cite[Chapter~II, Proposition~1.1(b)]{Weibel2013} gives
\[
 [P]=[Q]\ \text{in }G \quad\Longleftrightarrow\quad P\sqcup R\sim Q\sqcup R\ \text{for some }R,
\]
where $R$ ranges over finite disjoint unions of rational polyhedral sets.

Recall that an abelian-group-valued function $\phi$ on lattice polytopes is a \emph{lattice-invariant valuation} if
$\phi(\varnothing)=0$, $\phi(gB)=\phi(B)$ for every $g\in\Aff_d(\Z)$, and
\[
 \phi(B\cup C)+\phi(B\cap C)=\phi(B)+\phi(C)
\]
whenever $B,C,B\cup C$, and $B\cap C$ are lattice polytopes or empty. 
For the map $B\mapsto[B]$, the first two properties hold by construction. 
The disjoint partitions of $B$ and $C$ into their intersection and respective differences give
\[
 [B]+[C]=[B\setminus C]+[C\setminus B]+2[B\cap C]=[B\cup C]+[B\cap C].
\]
Hence $B\mapsto[B]$ is a lattice-invariant valuation with values in $G$.

Let $\Delta_0=\{0\}$ and $\Delta_j=\conv(0,e_1,\ldots,e_j)$ for $1\leq j\leq d$, where $e_1,\ldots,e_d$ form the standard basis of $\Z^d$. 
For the standard simplices $\Delta_j$, we have $\#(n\relint(\Delta_j)\cap\Z^d)=\binom{n-1}{j}$ for $n\geq1$
and $0\leq j\leq d$~\cite[Lemma~7.2]{JS2018} (or see \cite[Section 2.3]{BR2015}). 
These binomial polynomials have degrees $0,\ldots,d$, respectively. 
Thus the Ehrhart polynomial of every lattice polytope $B\subset\R^d$ has a unique expansion
\[
 L_B(n)=\sum_{j=0}^{d} f_j^*(B)\binom{n-1}{j}.
\]
In particular, $f_0^*(B)=L_B(1)$. At $n=r+1$, for $1\leq r\leq d$, the expansion reduces to
\[
 f_r^*(B)=L_B(r+1)-\sum_{j=0}^{r-1}\binom{r}{j} f_j^*(B),
\]
since $\binom{r}{r}=1$ and $\binom{r}{j}=0$ for $j>r$. 
It follows by induction that all $f_j^*(B)$ are integers.

The Betke--Kneser theorem~\cite{BK1985}, in the form of Jochemko and Sanyal~\cite[Theorem~6.8 and Lemma~7.2]{JS2018},
expresses every lattice-invariant valuation $\phi$ with values in an abelian group as
\[
 \phi(B)=\sum_{j=0}^{d} f_j^*(B)\,\phi\bigl(\relint(\Delta_j)\bigr).
\]
If $F_1,\ldots,F_s$ are the nonempty proper faces of a lattice simplex $\sigma$, the value on its relative interior is defined by
\[
 \phi(\relint(\sigma))=\phi(\sigma)-\sum_{i=1}^{s}\phi(\relint(F_i)),
 \qquad
 \sigma=\relint(\sigma)\sqcup\bigsqcup_{i=1}^{s}\relint(F_i).
\]
Here $s=0$ when $\sigma$ is a vertex. 
The disjoint union on the right shows by induction on $\dim\sigma$ that the recursive value for $B\mapsto[B]$ is
$[\relint(\sigma)]$. 
Now $L_P=L_Q$ gives $f_j^*(P)=f_j^*(Q)$ for $0\leq j\leq d$ by uniqueness of the expansion. Consequently,
\[
 [P]=\sum_{j=0}^{d} f_j^*(P)[\relint(\Delta_j)]=\sum_{j=0}^{d} f_j^*(Q)[\relint(\Delta_j)]=[Q].
\]
The assertion follows from the group completion criterion.
\end{proof}

\subsection{Proof of the main theorem}

We prove the following cancellation theorem in \cref{sec:cancellation}.

\begin{theorem}\label{cancel:thm}
Let $d\geq2$, and let $P,Q\subset\R^d$ be full-dimensional lattice polytopes. 
If $P\sqcup R\sim Q\sqcup R$ for some finite disjoint union $R$ of rational polyhedral sets, then $P\sim Q$.
\end{theorem}

We now prove our main theorem under the assumption that \cref{cancel:thm} holds.

\begin{proof}[Proof of \cref{main:theorem}]
The lattice-point count following \cref{main:theorem} proves $P\sim Q\Longrightarrow L_P=L_Q$. 
Suppose now that $L_P=L_Q$. If either polytope is empty, the common value at $n=1$ is zero. 
A nonempty lattice polytope contains a lattice vertex, so both polytopes are empty and the empty partitions suffice. 
If both polytoeps are nonempty, we have 
$$k=\dim P=\deg L_P=\deg L_Q=\dim Q,$$
where $k$ denotes their common dimension. 
If $k=0$, the two polytopes are lattice points and an integral translation carries $P$ onto $Q$.

Suppose that $k\geq1$. For each $B\in\{P,Q\}$, we mey choose a vertex $v$ of $B$. Set $W=\operatorname{span}_{\R}(B-v)$ and
$\Lambda=W\cap\Z^d$. The differences of vertices of $B$ span $W$. Thus, $\Lambda$ has rank $k$. 
Since $\Lambda$ contains all lattice points in its real span $W$, the lattice basis extension theorem~\cite[Chapter~1, \S3, Theorem~5]{GruberLekkerkerker1987} gives a basis of $\Z^d$ whose first $k$ vectors form a basis of $\Lambda$. 
Let $U$ be the matrix with these $d$ basis vectors as its columns. The affine unimodular map $T_B(x)=U^{-1}(x-v)$ satisfies
\[
 T_B(v+W)=\R^k\times\{0\},\qquad T_B(v+\Lambda)=\Z^k\times\{0\}.
\]
Thus $T_B(B)=B'\times\{0\}$ for a full-dimensional lattice polytope $B'\subset\R^k$. For every $n\geq1$, the map
$x\mapsto U^{-1}(x-nv)$ carries the lattice points of $nB$ bijectively onto those of $nB'\times\{0\}$. In particular,
$L_{P'}=L_P=L_Q=L_{Q'}$.

If $k=1$, an interval with integer endpoints $a\leq b$ satisfies
\[
 L_{[a,b]}(n)=\#([na,nb]\cap\Z)=n(b-a)+1\qquad(n\geq1).
\]
Thus $P'$ and $Q'$ have equal lengths and differ by an integral translation. 
For $k\geq2$, \cref{stable:lem:sum} yields $P'\sqcup R\sim Q'\sqcup R$ in $\R^k$ for some $R$. 
Hence, we obtain $P'\sim Q'$ by \cref{cancel:thm}.

In both cases, extend each map $g(x)=Ax+b$ of the equidecomposition in $\R^k$ to $\R^k\times\R^{d-k}$ by
$$\widehat g(x,z)=(Ax+b,z).$$
The linear part of $\widehat g$ has determinant $\det A=\pm1$, and its translation vector is $(b,0)\in\Z^d$. 
The maps $T_Q^{-1}\circ\widehat g\circ T_P$ therefore carry the corresponding pieces of $P$ onto those of $Q$ by affine unimodular transformations in $\R^d$.
\end{proof}

\section{Stable equidecomposability}\label{Section-Three-Small}

Our main objective now is to prove \cref{cancel:thm}; for this purpose, we first prove the following lemma.
This lemma shows that, in some sense, we can make $R$ sufficiently small.

\begin{lemma}\label{stable:lem:small}
Suppose that $X\sqcup R\sim Y\sqcup R$ for finite disjoint unions of rational polyhedral sets. Let $\mu$ denote either $d$-dimensional volume or the number of points in $\frac{1}{m}\Z^d$ for a fixed integer $m\geq1$, summed over the labels. 
In other words, 
$$\mu(R) = \sum_{\nu=1}^s \mathrm{vol}(R_\nu)\quad \text{or} \quad \mu(R) = \sum_{\nu=1}^s \#\left(R_\nu \cap \frac{1}{m}\mathbb{Z}^d\right).$$
For every $\varepsilon>0$, there is a rational polyhedral subset $R'\subseteq R$ in the same labels such that
\[
 X\sqcup R'\sim Y\sqcup R',\qquad \mu(R')<\varepsilon .
\]
\end{lemma}
\begin{proof}
Let $F\colon X\sqcup R\to Y\sqcup R$ be a piecewise unimodular bijection. 
In this proof we identify the two copies of $R$ by their labels and coordinates, 
and keep the labels of $X$ and $Y$ separate from those of $R$. 
Both measures $\mu$ are finite on the sets under consideration.
We now prove that both measures are preserved by $F$. 

Since $F$ is a piecewise unimodular bijection, we may partition its domain into finitely many pairwise disjoint rational polyhedral pieces $D_1,\dots,D_r$ such that, on each $D_i$, $F$ is an affine unimodular transformation
\[
g_i(x)=U_i x+b_i,\qquad U_i\in\mathrm{GL}_d(\mathbb Z),\ b_i\in\mathbb Z^d.
\]
For any rational polyhedral subset $A$ of the domain, since $F$ is a bijection, its image decomposes as the disjoint union
\[
F(A)=\bigsqcup_{i=1}^r g_i(A\cap D_i).
\]
Therefore, it suffices to verify that each $g_i$ satisfies $\mu(g_i(S))=\mu(S)$ for every set \(S\).
Since $U_i \in \mathrm{GL}_d(\mathbb{Z})$, we have $\det U_i = \pm 1$. Thus, $\vert{}\det U_i\vert{} = 1$ and $\mathrm{vol}(g_i(S)) = \mathrm{vol}(S)$.
It remains only to prove that $\frac{1}{m}\Z^d$ is preserved.
If $x \in \frac{1}{m}\mathbb{Z}^d$, we have 
$$g_i(x) = U_i\left(\frac{1}{m}z\right) + b_i = \frac{1}{m}(U_i z + m b_i) \in \frac{1}{m}\mathbb{Z}^d\quad \text{for some }z \in \mathbb{Z}^d.$$
Conversely, since $\det U_i=\pm1$, the inverse matrix $U_i^{-1}$ is again integral. Hence the inverse map
$g_i^{-1}(y)=U_i^{-1}(y-b_i)=U_i^{-1}y-U_i^{-1}b_i$
also belongs to $\mathrm{Aff}_d(\mathbb Z)$. 
By the same computation, if $g_i(x)\in\frac1m\mathbb Z^d$, then $x=g_i^{-1}(g_i(x))\in\frac1m\mathbb Z^d$.
Thus, this preserves $\frac{1}{m}\Z^d$ in both directions.

The fixed points of $F$ in $R$ form a rational polyhedral set, since on each piece they are defined by the affine equation
$F(x)=x$ in the same label. We may delete them from both sides.
If $D\subseteq R$ is rational polyhedral and $F(D)\cap D=\varnothing$, we may also delete $D$. Indeed, for $x\in X\sqcup(R\setminus D)$ set
\[ F_D(x)= \begin{cases}
 F(x) & F(x)\notin D,\\
 F(F(x)) & F(x)\in D .
 \end{cases}
\]
In the second case $F(F(x))\notin D$. The same rule for $F^{-1}$ reverses these one- or two-step paths. 
Thus, $F_D$ is a bijection onto $Y\sqcup(R\setminus D)$. 
The piecewise definition of $F_D$ partitions the domain $X\sqcup(R\setminus D)$ into two disjoint parts:
$$A_1 = \{x \in X \sqcup (R \setminus D) : F(x) \notin D\} = \bigl(X \sqcup (R \setminus D)\bigr) \setminus F^{-1}(D)$$
and
$$A_2 = \{x \in X \sqcup (R \setminus D) : F(x) \in D\} = \bigl(X \sqcup (R \setminus D)\bigr) \cap F^{-1}(D).$$
Its two domains are rational polyhedral.
Since $F_D\vert{}_{A_1} = F\vert{}_{A_1}$ and $F_D\vert{}_{A_2} = (F\vert{}_D) \circ (F\vert{}_{A_2})$, each restriction is piecewise unimodular.

It remains to choose $D$ of sufficiently large measure. 
Suppose that the remaining $R$ has positive measure and contains no fixed point. 
In each label partition $R$ by the half-open dyadic cubes of side $2^{-n}$. 
Each such cube is of the form
$$Q = \left[\frac{a_1}{2^n}, \frac{a_1+1}{2^n}\right) \times \left[\frac{a_2}{2^n}, \frac{a_2+1}{2^n}\right) \times \cdots \times \left[\frac{a_d}{2^n}, \frac{a_d+1}{2^n}\right), \qquad a_1,\dots,a_d \in \mathbb{Z}.$$
Let
\[
B_n=\bigl\{\,x\in R:\ x \text{ and } F(x) \text{ lie in the same labeled }2^{-n}\text{-cube}\,\bigr\}.
\]
The points $x\in R$ for which $F(x)$ belongs to the same labeled cube as $x$ form a decreasing sequence of sets as $n$ increases: 
$B_1 \supseteq B_2 \supseteq B_3 \supseteq \cdots$.
Their intersection is empty, i.e., $\bigcap_{n=1}^\infty B_n = \varnothing$: two distinct points eventually lie in different cubes, and different labels stay distinct. 
By continuity of $\mu$ from above, we have 
$$\lim_{n\to\infty} \mu(B_n) = \mu\left(\bigcap_{n=1}^\infty B_n\right)= \mu(\varnothing) = 0.$$
Since $\mu(R)>0$, the limit $\mu(B_n)\to 0$ implies that there exists a sufficiently large positive integer $n$ such that
$\mu(B_n)\le \frac{\mu(R)}{2}$.
Now fix this sufficiently large $n$, and denote the nonempty parts of this partition of $R$ simply by $C_1,\dots,C_s$. Then we have
$$R = \bigsqcup_{i=1}^s C_i =\bigsqcup_{i=1}^s \left(\bigl(C_i \cap F^{-1}(C_i)\bigr) \ \sqcup\ \bigl(C_i \setminus F^{-1}(C_i)\bigr)\right)=B_n\ \sqcup\ W,\quad \text{where }W=\bigcup_{i=1}^{s}\bigl(C_i\setminus F^{-1}(C_i)\bigr).$$
Therefore, we obtain
$$\mu(W) = \mu(R) - \mu(B_n) \ge \mu(R) - \frac{\mu(R)}{2} = \frac{\mu(R)}{2}.$$

We have partitioned $R$ into $s$ pairwise disjoint nonempty blocks $C_1,\dots,C_s$. 
Now, for every subset $I\subseteq\{1,\dots,s\}$ (including the empty set $\varnothing$), let
$V_I=\bigcup_{i\in I}C_i$ be the union of the selected blocks. 
Since $\{1,\dots,s\}$ has $2^s$ subsets, there are $2^s$ such unions, denoted $V_1,\dots,V_{2^s}$.
For each such union, set $D_j=V_j\setminus F^{-1}(V_j)= \{x \in V_j : F(x) \notin V_j\}$. 
Then $D_j\cap F(D_j)=\varnothing$.
Therefore,
$$x \in D_j \iff x \in V_j \text{ and } F(x) \notin V_j.$$
For a given $x\in W$, we consider how many of the $2^s$ candidate sets $D_1,\dots,D_{2^s}$ contain $x$.
Recall that $x\in W$ means that $x$ lies in a unique block $C_a$, while its image $F(x)$ does not lie in $C_a$.

Case 1: $F(x)$ remains in $R$ (but not in $C_a$).
Since $R=C_1\sqcup\cdots\sqcup C_s$, it follows that $F(x)$ must lie in another block $C_b$ with $b\neq a$.
When deciding which of $C_1,\dots,C_s$ are to be included in $V_j$, $C_a$ must be included (one choice), $C_b$ must be excluded (one choice), and each of the remaining $s-2$ blocks can be included or excluded independently (two choices each). Hence there are
\[
2^{s-2}=\frac14\cdot 2^s
\]
such $V_j$.

Case 2: $F(x) \in Y$. Since each $V_j$ is a subset of $R$, the condition $F(x)\notin V_j$ holds automatically. 
Hence $x\in D_j$ requires only $x\in V_j$. In this case, only $C_a$ is fixed, while the remaining $s-1$ blocks are chosen freely. There are
\[
2^{s-1}=\frac{1}{2}\cdot 2^s
\]
such $V_j$ satisfying the condition.

These two cases cover $W$.
For $a \neq b$, set $W_{a,b} = C_a \cap F^{-1}(C_b)$.
We also set $W_{a,\mathrm{out}} = C_a \cap F^{-1}(Y)$.
Then we have 
$$W = \left(\bigsqcup_{a \neq b} W_{a,b}\right) \sqcup \left(\bigsqcup_{a=1}^s W_{a,\mathrm{out}}\right).$$
We now turn to an arbitrary $D_j$ (with $V_j=\bigcup_{i\in I_j}C_i$). 
We have
$$D_j = \left(\bigsqcup_{a \in I_j,\, b \notin I_j} W_{a,b}\right) \sqcup \left(\bigsqcup_{a \in I_j} W_{a,\mathrm{out}}\right).$$
Therefore, we obtian
\begin{align*} 
\frac{1}{2^s}\sum_{j=1}^{2^s}\mu(D_j) &=\frac{1}{2^s}\left( \sum_{j=1}^{2^s} \left( \sum_{a \in I_j,\, b \notin I_j} \mu(W_{a,b}) + \sum_{a \in I_j} \mu(W_{a,\mathrm{out}}) \right)\right)
\\ &= \frac{1}{2^s} \left( \sum_{a \neq b} \underbrace{\#\{j : a \in I_j,\, b \notin I_j\}}_{=\, 2^{s-2}} \cdot \mu(W_{a,b}) + \sum_{a=1}^s \underbrace{\#\{j : a \in I_j\}}_{=\, 2^{s-1}} \cdot \mu(W_{a,\mathrm{out}})\right)
\\ &= \frac{1}{4}\sum_{a \neq b}\mu(W_{a,b}) + \frac{1}{2}\sum_{a=1}^s\mu(W_{a,\mathrm{out}}) 
\ge \frac{1}{4}\left(\sum_{a \neq b}\mu(W_{a,b}) + \sum_{a=1}^s\mu(W_{a,\mathrm{out}})\right) = \frac{1}{4}\mu(W). 
\end{align*}
It follows that 
\[
 \max_{1\leq j\leq 2^s}\mu(D_j) \ \geq\ \frac{1}{2^s}\sum_{j=1}^{2^s}\mu(D_j) \ \geq\ \frac{\mu(W)}{4} \ \geq\ \frac{\mu(R)}{8}.
\]
We delete a set $D_j$ attaining the maximum. 
At each repetition, we first remove the fixed points of the current bijection. 
After $k$ repetitions the remaining measure is at most $\bigl(\frac{7}{8}\bigr)^k\mu(R)$.
Because $\left(\frac78\right)^k\mu(R)\to0$ as $k\to\infty$, we need only finitely many steps $k$ to complete the proof.
\end{proof}

\section{Embeddings of sets of small volume}\label{sec:shears}

Throughout this section, $d\geq2$. 
A vector $v=(v_1,\ldots,v_d)\in\Z^d$ is \emph{primitive} if $\gcd(v_1,\ldots,v_d)=1$. 
A primitive vector extends to a lattice basis~\cite[Chapter~1, \S3, Theorem~5]{GruberLekkerkerker1987}.
For each primitive $v$, we fix such a basis whose last vector is $v$. 
Hence we can always find $d-1$ integer vectors $w_1,\dots,w_{d-1}\in\mathbb Z^d$ such that
$\{w_1,\dots,w_{d-1},v\}$ is a basis of $\mathbb Z^d$.
For the matrix $A=[\,w_1\ \cdots\ w_{d-1}\ v\,]$, whose columns form a lattice basis precisely when $A\in\mathrm{GL}_d(\mathbb Z)$.

Let $\pi_v\colon\R^d\to\R^{d-1}$ denote projection onto the first $d-1$ coordinates in this basis. 
Let 
$$x = y_1 w_1 + \cdots + y_{d-1} w_{d-1} + s v, \qquad y = (y_1, \dots, y_{d-1}) \in \mathbb{R}^{d-1},\ s \in \mathbb{R}.$$
We have $\pi_v(x) = y$.
Then $\pi_v$ is an integral linear map with $\ker\pi_v=\R v$ and $\pi_v(\Z^d)=\Z^{d-1}$.
For $m\in\Z^{d-1}$ and $b\in\Z$, we defined the \emph{shear} as
\begin{equation}\label{shear:eq:map}
 S^v_{m,b}(x)=x+\bigl(m\cdot\pi_v(x)+b\bigr)v
\end{equation}
Then we have
$$S_{m,b}^v(x) = \sum_{i=1}^{d-1} y_i w_i + s v + (m \cdot y + b)v = \sum_{i=1}^{d-1} y_i w_i + (s + m \cdot y + b)v.$$
Thus, the shear sends $(y,s)$ to $(y,s+m\cdot y+b)$ in these coordinates.
According to 
$$(y, s) \xrightarrow{\ S_{m,b}^v\ } (y,\, s + m\cdot y + b) \xrightarrow{\ S_{-m,-b}^v\ } (y,\, (s + m\cdot y + b) - m\cdot y - b) = (y, s),$$
its inverse is $S^v_{-m,-b}$. 
We see that $S_{m,b}^v(x) = U x + b v$, where $U x = x + (m \cdot \pi_v(x)) v$, $m \in \mathbb{Z}^{d-1}, v \in \mathbb{Z}^d$.
Therefore, $U$ is an integer matrix and $bv \in \mathbb{Z}^d$.
The linear part $U^{-1}$ of the inverse map $S_{-m,-b}^v$ is also an integral matrix.
From $(\det U)(\det U^{-1}) = 1$ (i.e., $\det U = \pm 1$), we have $S^v_{m,b}\in\Aff_d(\Z)$.

For any $B\subset\R^d$ and any real-valued function $a$ on $\pi_v(B)$, the map $x\mapsto x+a(\pi_v(x))v$ is injective on $B$.
Indeed, if $z=x+a(\pi_v(x))v$, then applying $\pi_v$ to both sides yields
$$\pi_v(z) = \pi_v(x) + a(\pi_v(x))\pi_v(v) = \pi_v(x).$$
Thus, we have $x=z-a(\pi_v(z))v$.
Since each image $z$ has at most one preimage $x$, the map $T$ is necessarily injective.

\subsection{Injections between cubes}

In this paper, by a \emph{compact set} we mean a bounded closed set.
In the following discussion, all cubes have sides parallel to the coordinate axes. 
We will fit a closed cube into two larger open cubes by shears.

\begin{lemma}\label{shear:lem:cubes}
Let $C$ be a closed rational cube, and let $J_1,J_2$ be disjoint open rational cubes, each of side length greater than that of $C$. There is a finite set $K_C\subset C\cap\Q^d$ such that every compact rational polyhedral set $B\subset C\setminus K_C$ admits a piecewise unimodular injection into $J_1\cup J_2$.
\end{lemma}
\begin{proof}
Write $C=c+[0,h]^d$ and $J_j=u_j+(0,h_j)^d$, where $h_j>h$ for $j=1,2$. 
The translations of $C$ into $J_j$ are given by the open box
$$W_j=\{w\in\R^d:C+w\subset J_j\}=u_j-c+(0,h_j-h)^d .$$
Since $d\geq2$, we may choose linearly independent vectors $w_1$ and $w_2$, where $w_j\in W_j\cap\Q^d$. 
Let $v_j$ be the primitive integer vector on the ray through $w_j$, and write $\pi_j=\pi_{v_j}$. 
The set $V_j = \{t \in \mathbb{R} : t v_j \in W_j\}$ is nonempty and open. 
Since $w_j = t_j v_j \in W_j$ for some $t_j$, we have $V_j\neq \varnothing$.
The map $\gamma(t)=t v_j$ is continuous from $\mathbb{R}$ to $\mathbb{R}^d$. Since $W_j$ is open in $\mathbb{R}^d$, its preimage
$V_j=\gamma^{-1}(W_j)$ under the continuous map $\gamma$ is necessarily open in $\mathbb{R}$.
Thus, there is a nonempty bounded open interval $I_j\subseteq V_j$ with rational endpoints such that 
$$t\in I_j\quad\Longrightarrow\quad tv_j\in W_j\quad\Longrightarrow\quad C+t v_j\subset J_j.$$

Fix $j\in\{1,2\}$. On the line $\pi_j^{-1}(y)$ the possible scalar displacements in \eqref{shear:eq:map} form the group
\[
 G(y)=\{m\cdot y+b:m\in\Z^{d-1},\ b\in\Z\}=\Z+\sum_{i=1}^{d-1}\Z y_i .
\]
Whenever $G(y)$ intersects $I_j$ (i.e., $m\cdot y+b\in I_j$ for some $m,b$), the corresponding shear maps the portion of the line $\pi_j^{-1}(y)$ that meets $C$ into $J_j$.
Let $I_j=(\alpha,\beta)$ be an open interval of length $\lvert I_j\rvert=\beta-\alpha>0$.
Suppose that $G(y)$ contains a positive element $g$ with $0<g<\lvert I_j\rvert$. 
Taking the integer $k=\lfloor \alpha/g\rfloor+1$, we obtain
\[
\alpha<kg\le \alpha+g<\alpha+(\beta-\alpha)=\beta.
\]
Hence $kg\in(\alpha,\beta)=I_j$ and $kg\in G(y)$.
If $G(y) \cap I_j = \varnothing$, it contains no positive element less than $|I_j|$.
Therefore, every positive element of $G(y)$ must be at least $\lvert I_j\rvert$.
Thus, distinct elements of $G(y)$ are then separated by at least $|I_j|$.
Because $1\in G(y)$ and $G(y)\cap[0,1]$ is finite, there is a least positive element, say $a$. Note that $1\ge a \ge \vert{}I_j\vert{}$.
It is clear that $a\mathbb{Z} \subseteq G(y)$.
For any $x \in G(y)$, set $k = \lfloor x / a \rfloor \in \mathbb{Z}$ and $0\le r = x - k a<a$.
Thus, we have $r = x - k a\in G(y)$. 
Because $a$ is the least positive element of $G(y)$, it follows that $r=0$.
Therefore, $x = k a \in a\mathbb{Z}$. Furthermore, we have  $G(y)=a\Z$.
In particular $a=\frac{1}{q}$ for some integer $q\geq1$, and each $y_i$ is a multiple of $\frac{1}{q}$.
Thus $y$ is rational and $\operatorname{den}(y)|I_j|\leq1$.

The set
\[
 E_j=\{y\in\pi_j(C)\cap\Q^{d-1}:\operatorname{den}(y)|I_j|\leq1\}
\]
is finite, since $\pi_j(C)$ is bounded and each admissible denominator $q = \operatorname{den}(y)$ contributes only points of $\frac{1}{q}\Z^{d-1}$. 
For every $x\in C\setminus\pi_j^{-1}(E_j)$, we have $y = \pi_j(x)\in \pi_j(C)$ and $y \notin E_j$.
Thus, we have $G(y) \cap I_j \neq \varnothing$.
There is therefore a pair $(m,b)$ with
\begin{equation}\label{shear:eq:choice}
 m\cdot\pi_j(x)+b\in I_j.
\end{equation}
Set
$$K_C= C\cap\pi_1^{-1}(E_1)\cap\pi_2^{-1}(E_2)= \bigcup_{(y_1, y_2) \in E_1 \times E_2} \bigl\{x \in C : \pi_1(x) = y_1 \text{ and } \pi_2(x) = y_2\bigr\}.$$
For $y_1\in E_1$ and $y_2\in E_2$, the system $\pi_1(x)=y_1$, $\pi_2(x)=y_2$ has at most one solution.
This is because, if $x, x' \in \mathbb{R}^d$ are two solutions, then $\pi_1(x - x') =0$ and $\pi_2(x - x') =0$.
However, $\ker\pi_1\cap\ker\pi_2=\R v_1\cap\R v_2=\{0\}$.
Whenever it exists, the solution is rational by the rationality of this linear system.
Consequently, $K_C$ is a finite subset of $C\cap\Q^d$ (since $E_1$ and $E_2$ are finite).

Let $B\subset C\setminus K_C$ be compact and rational polyhedral.
For all triples $(j,m,b)$ in \eqref{shear:eq:choice}, define 
$$O_{j,m,b} = \bigl\{x \in \mathbb{R}^d : m \cdot \pi_j(x) + b \in I_j\bigr\}.$$
Since $I_j$ is an open interval and the preimage of an open set under a continuous map is open, $O_{j,m,b}$ is open set.
These open sets cover $B$.
By the definition of a compact set (every open cover admits a finite subcover), 
there exist finitely many sets $O_1,\dots,O_s$ whose union already covers $B$.
Among these $s$ open sets, we place the one corresponding to direction $v_1$ first.
Let $S_k = S_{m_k, b_k}^{v_{j_k}}$ be the shear for $O_k$. 
Set
\[ B_k=(B\cap O_k)\setminus\bigcup_{i=1}^{k-1}O_i,\qquad T(x)=S_k(x)\quad(x\in B_k,\ 1\leq k\leq s).
\]
The sets $B_k$ partition $B$ and are rational polyhedral because each $O_k$ is defined by two strict rational affine inequalities: 
$$\alpha_{j_k} < m_k \cdot \pi_{j_k}(x) + b_k < \beta_{j_k}.$$
For $S_k$ of direction $v_j$, we have $x \in B \subset C$, $B_k \subseteq O_k$, and $t = m_k \cdot \pi_j(x) + b_k \in I_j$.
Thus, we have
$$T(x) = S_k(x) = x + t v_j \in C + t v_j \subset J_j.$$
On the points assigned to direction $v_j$, the chosen shear is the first admissible shear of this direction. 
Its displacement depends only on $\pi_j(x)$ by \eqref{shear:eq:choice}. 
Thus the map is injective on those points by the observation after \eqref{shear:eq:map}. 
The two images lie in disjoint cubes ($J_1 \cap J_2 = \varnothing$), so $T$ is injective on $B$.

This completes the proof.
\end{proof}

\subsection{An embedding into a rational polytope}

\begin{proposition}\label{shear:prop:embedding}
Let $H\subset\R^d$ be a full-dimensional rational polytope containing $[0,e_1]$, where $d\geq2$. 
There is a number $\eta>0$ such that for each finite disjoint union $R$ of rational polyhedral sets with
$\vol(R)<\eta$, there is a finite set $E$ of rational points of $R$ and a piecewise unimodular injection $R\setminus E\hookrightarrow H$.
\end{proposition}
\begin{proof}
We may choose a closed rational cube $J\subset\operatorname{int}H$ disjoint from $[0,e_1]$. 
Such a cube exists since $d\geq2$. 
Let $L$ be its side length and set $\eta=\frac{L^d}{2^{d+1}}$. 
For a positive integer $n$, we now consider the half-open grid of mesh $h=\frac{L}{2n}$ in each label of $R = \bigsqcup_{\nu=1}^s R_\nu$: 
$$D_z = h z + [0, h)^d = [h z_1, h z_1 + h) \times \cdots \times [h z_d, h z_d + h), \qquad z = (z_1, \dots, z_d) \in \mathbb{Z}^d.$$
For each label $\nu$, let $a_{h,\nu}$ be the number of grid squares $D$ such that $D\cap R_\nu\neq\varnothing$.
Then $a_h = \sum_{\nu=1}^s a_{h,\nu}$ is a nonnegative integer. 
For each label $\nu$, let $U_{n,\nu}$ be the union of all grid cubes intersecting $R_\nu$; then let
$$U_n=\bigsqcup_{\nu=1}^s U_{n,\nu}$$
be the disjoint union over all labels. 
Then $a_h h^d=\operatorname{vol}(U_n)$.
From $R_\nu \subseteq U_{n,\nu}$, we have 
$$\operatorname{vol}(R_\nu) \le \operatorname{vol}(U_{n,\nu}) = a_{h,\nu} h^d\quad \text{and}\quad \operatorname{vol}(R) \le a_h h^d.$$

Let $x\in U_{n,\nu}$ be arbitrary. Then $x$ lies in some cube $D$ of side length $h$ that intersects $R_\nu$. 
Since $D\cap R_\nu\neq\varnothing$, we can choose a point $y\in D\cap R_\nu\subseteq\overline{R_\nu}$ in the same cube $D$.
Then we have $\vert{}x_i - y_i\vert{} \le h$ and 
$$\Vert{}x - y\Vert{}_2 = \sqrt{\sum_{i=1}^d (x_i - y_i)^2} \le \sqrt{d h^2} = \sqrt{d}\,h.$$
We define the closed $\delta$-neighborhood of the closed set $\overline{R_\nu}$ by
\[
N_\delta(\overline{R_\nu})=\bigl\{x\in\mathbb{R}^d:\operatorname{dist}(x,\overline{R_\nu})\le \delta\bigr\}, \qquad \text{ where }
\operatorname{dist} \text{ denotes distance}.
\]
For $\delta_n = \sqrt{d}\frac{L}{2n}$, we have $U_{n,\nu} \subseteq N_{\sqrt{d}\,h}(\overline{R_\nu})$ and 
$$N_{\delta_1}(\overline{R_\nu}) \supseteq N_{\delta_2}(\overline{R_\nu}) \supseteq N_{\delta_3}(\overline{R_\nu}) \supseteq \cdots.$$
It follows that
$$\bigcap_{n=1}^\infty N_{\delta_n}(\overline{R_\nu}) = \overline{R_\nu}.$$
Since the first neighborhood $N_{\delta_1}(\overline{R_\nu})$ is bounded, we obtain 
$$\lim_{n\to\infty} \operatorname{vol}\bigl(N_{\delta_n}(\overline{R_\nu})\bigr) = \operatorname{vol}(\overline{R_\nu}).$$
We know that $\overline{R}$ has the same volume as $R$ because $\partial R$ has volume zero.
Therefore, we obtain 
$$\operatorname{vol}(R) \le a_h h^d \le \sum_{\nu=1}^s \operatorname{vol}\bigl(N_{\delta_n}(\overline{R_\nu})\bigr) \xrightarrow{\ n\to\infty\ } \operatorname{vol}(\overline{R}) = \operatorname{vol}(R).$$
Thus, we have
$$\lim_{n\to\infty} a_h h^d=\vol(R)<\frac{L^d}{2^{d+1}}.$$
Thus for a sufficiently large $n$, we have $2a_h\leq n^d$ by $h = \frac{L}{2n}$. 

The cube $J$ has side length $L$. Each of its coordinate edges is divided uniformly into $n$ equal segments, each of length exactly
$\frac{L}{n}=2\cdot\frac{L}{2n}=2h$.
By subdividing $J$ simultaneously in this way in each of the $d$ coordinate directions, we cut $J$ into $n^d$ small cubes. 
Taking their interiors, we obtain $n^d$ pairwise disjoint open rational subcubes, all of side length $2h$ and all contained in $J$.
Since $n^d\ge 2a_h$, we assign two of them to each counted source cube, with all assignments disjoint.

For each counted half-open cube $D$, let $K_{\overline D}$ be the finite set in \cref{shear:lem:cubes} for its closure and its assigned pair. Set $K=\bigcup_D K_{\overline D}$, with the source labels retained. 
If $N$ is any open rational polyhedral neighborhood of $K$ in these labels, then $\overline D\setminus N$ is compact and
disjoint from $K_{\overline D}$. 
By \cref{shear:lem:cubes}, it embeds into the two assigned subcubes:
$$T_D : \overline{D} \setminus N \hookrightarrow J_{D,1} \cup J_{D,2}.$$
Since $(R \cap D) \setminus N \subseteq \overline{D} \setminus N$, it follows that $(R\cap D)\setminus N$ is a rational polyhedral subset.
Restricting the piecewise unimodular injection $T_D$ to $(R\cap D)\setminus N$ still yields a piecewise unimodular injection.
Since $R \setminus N = \bigsqcup_D \bigl((R \cap D) \setminus N\bigr)$, 
Using the corresponding restriction $T_D|_{(R\cap D)\setminus N}$ on each piece, we glue these maps together to obtain a well-defined piecewise unimodular injection
\[
T: R\setminus N\ \hookrightarrow\ J .
\]

We next choose $N$. For each $p\in K$, let $q=\operatorname{den}(p)$ and set $r_q=\frac{1}{q}e_1$. 
Thus, $r_q \in [0, e_1] \subset H$.
In dimension $d\geq2$, two rational points of the same denominator are in the same $\Aff_d(\Z)$-orbit \cite[Corollary~10]{CM2017}. Thus there is $g_p\in\Aff_d(\Z)$ with $g_p(p)=r_q$. 
For each $r_q$, we choose an open ball $B_q$ whose closure lies in $\operatorname{int}H\setminus\{r_q\}$. 
The directions from $r_q$ that meet this ball form a nonempty open set $U_q$ on the unit sphere, i.e., 
$$U_q = \bigl\{u \in S^{d-1} : r_q + t u \in B_q \text{ for some } t>0\bigr\} = \left\{\frac{y - r_q}{\Vert{}y - r_q\Vert{}} : y \in B_q\right\}.$$
By convexity, the segments from $r_q$ to the ball $B_q$ lie in $H$.
In every direction, it stays in $H$ for at least the distance $\delta_q=\operatorname{dist}(r_q,B_q)$.

For each $p$ and each orthant of $z=g_p(x)-r_q$, according to the signs of the $d$ coordinates of $z=(z_1,\dots,z_d)$, the space $\mathbb{R}^d\setminus\{0\}$ can be partitioned into $2^d$ orthants.
Let $C\subset U_q$ be a sufficiently small open spherical cap in $U_q$, i.e. a small spherical disk centered at a unit vector $u_0\in U_q$ with angular radius $\theta$:
$C=\bigl\{u\in S^{d-1}: u\cdot u_0>\cos\theta\bigr\}$, $0<\theta<\frac{\pi}{2}$.
By taking all positive real multiples of the unit directions in $C$, defines the cone
$$V=\{tu:t>0,\ u\in C\}
=\bigl\{w\in\mathbb R^d\setminus\{0\}: w\cdot u_0>\|w\|\cos\theta\bigr\}.$$
Let $p\in K$, and let $\mathcal O$ be one of the $2^d$ orthants of $z=g_p(x)-r_q$.
For all pairs $(p, \mathcal{O})$ with the same $r_q$, we may choose the cones pairwise disjoint.
Since $K$ is finite and each $p\in K$ has only $2^d$ orthants, the total number of pairs $(p,\mathcal O)$ corresponding to the same $r_q$ is at most $2^d\,\#K$. This is a finite positive integer, denoted by $\kappa$.
For $d\ge 2$, since $U_q$ is nonempty open set, $U_q$ necessarily contains $\kappa$ pairwise disjoint small spherical caps $C_i$ respect to different $u_i$.
The positive cones $V_i=\mathbb{R}_{>0}C_i$ generated by them are precisely $\kappa$ pairwise disjoint open convex cones.

We give the affine map for one orthant. 
Let $u_1,\ldots,u_d$ be its signed coordinate vectors. 
We may choose an integral vector $v\in V$ not parallel to $u_1$ and an integral linear form $\ell$ (of the form $\ell(x) = a_1 x_1 + \cdots + a_d x_d$, $a_i \in \mathbb{Z}$) with $\ell(v)=0$ and $\ell(u_1)\ne0$.
Such a form exists because $v$ and $u_1$ are independent rational vectors. 
For some integer $k$, the map $S(x)=x+kq\ell(x)v$ satisfies $S(u_1)\in V$. 
Indeed, as $k\ell(u_1)$ tends to $+\infty$, the direction of $S(u_1)=u_1+kq\ell(u_1)v=kq\ell(u_1)\left(\frac{u_1}{kq\ell(u_1)}+v\right)$ tends to that of $v$. 
Note that \(V\) is an open set and is a cone.
The map $T(x) = x - kq\ell(x)v$ is its inverse. since $\ell(v)=0$ and 
$$\ell\bigl(S(x)\bigr) = \ell\bigl(x + kq\ell(x)v\bigr) = \ell(x) + kq\ell(x)\ell(v) = \ell(x),$$
we have
$$T\bigl(S(x)\bigr) = S(x) - kq\ell\bigl(S(x)\bigr)v = \bigl(x + kq\ell(x)v\bigr) - kq\ell(x)v = x.$$
Similarly, we have $S(T(x)) = x$
Since $k,q\in\mathbb Z$, $\ell$ is an integral linear form, and $v\in\mathbb Z^d$, both $S$ and $T$ are integer matrices with respect to the standard basis. As $S$ and $T$ are inverse to each other, $\det S\,\det T=1$, it follows that $\det S=\pm1$, and hence $S\in\mathrm{GL}_d(\mathbb Z)$.
As $V$ is open, for some positive integer $t$ ( $t \to +\infty$), we have
$$S(u_1)\in V,\qquad  S(u_j) + t q S(u_1) = t q \left(\frac{1}{tq}S(u_j) + S(u_1)\right)\in V\quad(2\leq j\leq d).$$

Let $M$ be the linear map with $M(u_1)=S(u_1)$ and $M(u_j)=S(u_j)+tqS(u_1)$ for $2\leq j\leq d$. 
The vectors $S(u_j)$ form a lattice basis since $u_j$ is a lattice basis, and adding multiples of its first vector to the others preserves that property. 
Thus $M\in\GL_d(\Z)$. 
Moreover, $M(u_j)\equiv u_j\pmod q$ for $1\leq j\leq d$, so $M\equiv I\pmod q$.
Let $z=\sum_{j=1}^d \alpha_j u_j$ be an arbitrary nonzero vector in the closed orthant, where $\alpha_j\ge 0$ and at least one $\alpha_j>0$. Let $\Lambda=\sum_{j=1}^d \alpha_j>0$.
According 
$$M z = \sum_{j=1}^d \alpha_j (M u_j) = \Lambda \sum_{j=1}^d \frac{\alpha_j}{\Lambda} (M u_j)$$
and $V$ is both an open convex set and a cone, we have $M(z)\in V$.
Moreover, by 
$$r_q+M(g_p(x)-r_q)=M g_p(x)+(I-M)r_q,\qquad M \equiv I \pmod q, \qquad r_q = \frac{1}{q}e_1,$$
we have $(I-M)r_q\in\Z^d$.
From $g_p \in \mathrm{Aff}_d(\mathbb{Z})$, we set $g_p(x) = U x + b$, where $U \in \mathrm{GL}_d(\mathbb{Z})$, $b \in \mathbb{Z}^d$.
According to $MU \in \mathrm{GL}_d(\mathbb{Z})$, $Mb \in \mathbb{Z}^d$, and $(I - M)r_q \in \mathbb{Z}^d$, 
$$x \longmapsto r_q+M(g_p(x)-r_q)= (MU)x + \bigl(Mb + (I - M)r_q\bigr)$$
is an affine unimodular map on its piece.
That is, if $x$ lies in this orthant of a punctured neighborhood of $p$, then the image point $r_q+M(g_p(x)-r_q)$ lies strictly in $r_q+V$.

When proving $Mz\in V$, different closed orthants overlap on the coordinate hyperplanes (where some component $z_i=0$). 
We now partition $\mathbb R^d\setminus\{0\}$ into $2^d$ pairwise disjoint pieces: for each sign vector $\varepsilon=(\varepsilon_1,\dots,\varepsilon_d)\in\{+1,-1\}^d$, the corresponding half-open orthant $\mathcal O_\varepsilon$ is defined as follows: if $\varepsilon_i=+1$, require $z_i\ge0$ (with $z_i=0$ assigned to the positive sign); if $\varepsilon_i=-1$, require $z_i<0$.
Note that the conclusion $Mz\in V$ proved in the previous paragraph remains valid throughout $\mathcal{O}_\varepsilon$.
In each source label, we may choose pairwise disjoint rational open cubes $C_p = p + (-\rho_p,\, \rho_p)^d$, $\rho_p \in \mathbb{Q}_{>0}$, centered at its points $p\in K$. 
Every bounding hyperplane of $C_p$ is given by a rational affine inequality; hence $C_p$ is an open rational polyhedron.

Let
\[
F_{p,\varepsilon}(x)=r_q+M_{p,\varepsilon}\bigl(g_p(x)-r_q\bigr)
\]
denote the affine unimodular map constructed from the orthant $\mathcal O_\varepsilon$ of $p$, where $p$ has denominator $q$.
We have $F_{p,\varepsilon}(p) = r_q + M_{p,\varepsilon}(0) = r_q$.
Recall the open ball $B_q\subset \operatorname{int}H\setminus\{r_q\}$ at $r_q$, and the resulting uniform radius
$\delta_q=\operatorname{dist}(r_q,B_q)>0$. Whenever the displacement vector $w$ from $r_q$ lies in the cone $V_{p,\varepsilon}$ corresponding to the open set of inward directions and satisfies $\|w\|\le \delta_q$, the point $r_q+w$ necessarily remains in $H$.

By continuity of $F_{p,\varepsilon}$, for each fixed $\varepsilon\in\{+1,-1\}^d$, there exists a positive rational number $\rho_{p,\varepsilon}>0$ such that
\[x\in p+(-\rho_{p,\varepsilon},\rho_{p,\varepsilon})^d\quad\Longrightarrow\quad\|F_{p,\varepsilon}(x)-r_q\|<\delta_q.
\]
Since there are only $2^d$ orthants, it suffices to shrink the half-side length of $C_p$ to at most $\min_{\varepsilon}\rho_{p,\varepsilon}$. 
Then for every $x\in C_p\setminus\{p\}$, its image under the map corresponding to the orthant containing $x$, namely $F_{p,\varepsilon}(x)=r_q+M_{p,\varepsilon}z$, satisfies both
\[M_{p,\varepsilon}z\in V_{p,\varepsilon} \qquad (\text{the inward direction toward }H)
\]
and
\[
\|M_{p,\varepsilon}z\|=\|F_{p,\varepsilon}(x)-r_q\|<\delta_q.
\]
That is, we may shrink $C_p$ so that all images of $C_p\setminus\{p\}$ stay within the common radius of the inward directions at $r_q$. 
We also take disjoint balls around distinct $r_q$ avoiding $J$ (since $\operatorname{dist}(r_q, J)>0$) and shrink $C_p$ so that its images are in the corresponding ball. 
For equal apices, the distinct cones separate the images, and each orthant map is injective. 
The orthant conditions are rational affine inequalities after the change of coordinates $g_p$. 
We have thus constructed a piecewise unimodular injection
\[
 R\cap(N\setminus K)\ \hookrightarrow\ H\setminus J,\qquad N=\bigcup_{p\in K}C_p .
\]

Let $E=R\cap K$ be the finite set of rational points, with the label of each point in $R$ retained.
Since $K \subseteq N$, we have 
$$R \setminus E = R \setminus K = (R \setminus N)\ \sqcup\ \bigl(R \cap (N \setminus K)\bigr).$$
For $R \setminus N$, since $N=\bigcup_{p\in K} C_p$ is exactly an open rational polyhedral neighborhood of $K$, 
we have proved that there exists a piecewise unimodular injection
$$R\setminus N \hookrightarrow J\subset H.$$
For $R \cap (N \setminus K)$, we have just constructed a piecewise unimodular injection
$$ R \cap (N \setminus K) \hookrightarrow H \setminus J.$$
Consequently, we obtain an piecewise unimodular injection $R \setminus E \hookrightarrow H$.
This completes the proof.
\end{proof}

\subsection{Proof of \cref{cancel:thm}}\label{sec:cancellation}

\begin{proof}[Proof of \cref{cancel:thm}]
We first make independent affine unimodular changes of coordinates in $P$ and $Q$. 
This ensures that the transformed polytopes each have a lattice edge containing a segment of the form $[u,u+v]$, where $u\in\mathbb Z^d$ and $v$ is primitive.
We can send this segment to $[0,e_1]$ by translating by $-u$ and then applying a change of lattice basis.
Note that these two operations together form an affine unimodular transformation.
Both transformed polytopes then contain the line segment $[0,e_1]$.

For either transformed polytope $B$, the hyperplane $x_1=\frac{1}{2}$ meets $\operatorname{int}B$. 
Indeed, in any sufficiently small neighborhood of $0$, one can find an interior point $p_0\in\operatorname{int}B$; likewise, in any sufficiently small neighborhood of $e_1$, one can find an interior point $p_1\in\operatorname{int}B$.
The line segment joining $p_0$ and $p_1$ passes through $\operatorname{int} B\cap\{x_1=\frac12\}$.
The section thus contains a rational interior point $(\frac{1}{2},w)$ with $0\ne w\in\Q^{d-1}$.
We again use a change of lattice basis in the last $d-1$ coordinates that sends the primitive direction of $w$ to the positive first coordinate direction there.
This change fixes $[0,e_1]$. 
The segment from $\frac{1}{2}e_1$ to the resulting interior point, except possibly for $\frac{1}{2}e_1$, lies in $\operatorname{int}B$. 
It follows that $\frac{1}{2}e_1+t e_2$ is interior to both transformed polytopes for all sufficiently small $t>0$. 
We continue to write $P,Q$ for them.
Their intersection
\[ H=P\cap Q
\]
is a full-dimensional rational polytope containing $[0,e_1]$.
The original stable equivalence $P \sqcup R \sim Q \sqcup R$ is preserved by the coordinate changes on the two polytope labels.

Set $X=P\setminus H$ and $Y=Q\setminus H$. 
Since $P$, $Q$, and $H$ are rational polytopes and rational polyhedral sets are closed under set difference, 
$X$ and $Y$ are also rational polyhedral sets.
The hypothesis gives
\[
 X\sqcup(H\sqcup R)\sim Y\sqcup(H\sqcup R).
\]
Let $\eta$ be as in \cref{shear:prop:embedding} for this $H$.
By \cref{stable:lem:small} with $\mu$ (denoted volume), there is a common summand $R_1\subseteq H\sqcup R$ with $\vol(R_1)<\eta$ and
$X\sqcup R_1\sim Y\sqcup R_1$. 
By \cref{shear:prop:embedding}, there are a finite set $E\subseteq R_1$ of rational points and a piecewise unimodular injection $\varphi\colon R_1\setminus E\to H$.

We may choose a positive integer $m$ such that every point of $E$ has its coordinates in $\frac{1}{m}\Z^d$. 
We apply \cref{stable:lem:small} again, this time to $R_1$ with the counting measure $\mu$ on that grid and with $\varepsilon=1$. The resulting $R_2\subseteq R_1$ has fewer than one grid point $\mu(R_2) < 1$, hence $R_2\cap E=\varnothing$ and $j$ is defined throughout $R_2 \subseteq R_1 \setminus E$. In particular,
\[
 X\sqcup R_2\sim Y\sqcup R_2.
\]
The map $\varphi|_{R_2}:R_2\longrightarrow \varphi(R_2)\subseteq H$ is piecewise unimodular.
The set $\varphi(R_2)$ is rational polyhedral. 
Thus, we have $R_2\sim \varphi(R_2)\subseteq H$.
Since both $H$ and $\varphi(R_2)$ are rational polyhedral sets, their difference $H\setminus \varphi(R_2)$ is also a rational polyhedral set.
We add $H\setminus \varphi(R_2)$ to both sides of the stable equivalence:
$$X \sqcup R_2 \sqcup \bigl(H \setminus \varphi(R_2)\bigr) \sim Y \sqcup R_2 \sqcup \bigl(H \setminus \varphi(R_2)\bigr).$$
We then identify $R_2$ with $\varphi(R_2)$ on each side. This yields
\[
P=X\sqcup H\sim Y\sqcup H=Q .
\]
This completes the proof.
\end{proof}






\vspace{5mm}
\noindent
{\small \textbf{Acknowledgments:}}
Feihu Liu was partially supported by the Postdoctoral Fellowship Program and China Postdoctoral Science Foundation (Grant No. BX2026002).

\noindent{\small \textbf{Declaration of AI Assistance:}}
During the preparation of this manuscript, the authors used ChatGPT to assist in exploring possible approaches, checking technical details, and improving the exposition. All mathematical arguments, computations, proofs, and results were independently verified by the authors. The authors take full responsibility for the content of this manuscript.

\Needspace{8\baselineskip}
\begingroup
\small
\setlength{\bibsep}{3pt plus 1pt}

\endgroup

\end{document}